\documentclass[11pt,a4paper,reqno]{amsart}
\usepackage[T1]{fontenc}
\usepackage[utf8]{inputenc}
\usepackage{lmodern}
\usepackage[margin=28mm]{geometry}
\usepackage{amssymb,mathtools}
\usepackage{microtype}
\usepackage{tikz}
\usetikzlibrary{arrows.meta,calc}
\usepackage{needspace}
\usepackage{placeins}
\usepackage[colorlinks=true,linkcolor=blue!50!black,citecolor=blue!50!black,urlcolor=blue!50!black]{hyperref}
\numberwithin{equation}{section}
\newtheorem{theorem}{Theorem}[section]

\newtheorem{lemma}[theorem]{Lemma}
\theoremstyle{remark}

\newcommand{\R}{\mathbb R}
\newcommand{\E}{\mathbb E}
\newcommand{\Ptwo}{\mathcal P_2(\R^d)}
\newcommand{\weakcost}{\overline{\mathcal T}_2}
\newcommand{\dd}{\,\mathrm d}
\newcommand{\PSD}{\mathbb S_+^d}
\DeclareMathOperator*{\argmin}{argmin}
\title[Caffarelli's theorem via convex-order projections]
{Presenting a proof of Caffarelli's contraction theorem
via convex-order projections}
\author{Nathael Gozlan}
\address{Universit\'e Paris Cit\'e, CNRS, MAP5, F-75006 Paris, France}
\email{nathael.gozlan@u-pariscite.fr}
\date{December 7, 2026}
\hypersetup{pdfauthor={Nathael Gozlan}}

\begin{document}
\begin{abstract}
Let $\gamma_d$ be the standard Gaussian measure, and let
$\mu=e^V\gamma_d$ and $\nu=e^{-W}\gamma_d$ with $V$ and $W$ convex.
We give a direct proof of the fact that the forward $W_2$-projection of $\nu$ onto the
measures dominating $\mu$ in the convex order is $\mu$ itself, recovering Caffarelli's contraction theorem.
\end{abstract}
\maketitle

\section{Introduction}\label{sec:intro}

Let $\gamma_d$ be the standard Gaussian measure on $\R^d$. Caffarelli's
contraction theorem \cite{Caffarelli} is a global regularity result for
optimal transport. It states that if $\mu=e^V\gamma_d$ and
$\nu=e^{-W}\gamma_d$ are probability measures with $V$ and $W$ convex,
then the Brenier map from $\mu$ to $\nu$ is $1$-Lipschitz. In other words,
a measure that is more log-concave than $\gamma_d$ is the image, under a
contraction, of a measure that is less log-concave than $\gamma_d$. This
result plays an important role in functional inequalities, since
Lipschitz maps transfer many such inequalities from one measure to
another; see for instance \cite{CorderoErausquin2002, CFM, Harge2004,
CourtadeFathiPananjady2018, Milman2018}, and
\cite{DePhilippisFigalli2017} for rigidity and stability results.

As shown in \cite{GJ}, Caffarelli's theorem can be restated as a projection property for the
convex order. This reformulation is recalled below. In  \cite{FGP}, Fathi, Gozlan
and Prod'homme used this characterization, together with entropic regularization,
to give a new proof of Caffarelli's theorem.  \mbox{Chewi and
Pooladian~\cite{CP}} later gave a shorter proof based on covariance
inequalities for entropic optimal transport. The aim of this paper is to
present a direct proof of the projection property that does not rely on
entropic regularization.

\subsubsection*{Projections in the convex order.}
Denote by $\Ptwo$ the set of probability measures on the Euclidean space
$(\R^d,\|\,\cdot\,\|)$ with finite second moment. Recall that the
Wasserstein distance between $\eta_1,\eta_2\in\Ptwo$ is defined by
\[
W_2^2(\eta_1,\eta_2) = \inf_{\pi \in \Pi(\eta_1,\eta_2)} \int \|y-x\|^2 \dd \pi(x,y),
\]
where $\Pi(\eta_1,\eta_2)$ is the set of transport plans between
$\eta_1$ and $\eta_2$, that is, the set of probability measures on
$\R^d\times\R^d$ with marginals $\eta_1$ and $\eta_2$. It is well known
that $W_2$ is a distance on $\Ptwo$, which metrizes weak convergence
together with convergence of second moments. We say that $\eta_1$ is
dominated by $\eta_2$ in the convex order, and we write
$\eta_1\le_c\eta_2$, if $\int f\dd\eta_1\le\int f\dd\eta_2$ for all
convex functions $f:\R^d\to\R$.

Given $\mu,\nu\in\Ptwo$, we consider two metric projections for $W_2$
relative to the convex order. The \emph{backward projection} $\bar\mu$
is the projection of $\mu$ onto the set of probability measures
dominated by $\nu$:
\begin{equation}\label{eq:projections2}
 \bar\mu=\argmin_{\eta\le_c\nu}W_2^2(\mu,\eta).
\end{equation}
A \emph{forward projection} $\widetilde\nu$ is a projection of $\nu$
onto the set of probability measures that dominate $\mu$:
\begin{equation}\label{eq:projections1}
 \widetilde\nu\in\argmin_{\mu\le_c\eta}W_2^2(\eta,\nu).
\end{equation}
These projections were introduced in \cite{ACJ} (see also
\cite{GRSST,GJ}) and further studied in \cite{KR,AJ,GLS}. Both
projections always exist. The backward projection is always unique
\cite[Proposition~1.1]{GJ}, and the forward projection is unique when $\nu$
is absolutely continuous \cite[Theorem~4.1]{ACJ} (see \cite{AJ} for
examples of non-uniqueness). Extensions of the backward projection
problem to $\mathrm{CAT}(\kappa)$ spaces were recently obtained
in \cite{GMO}. Figure~\ref{fig:projections} below gives a
schematic picture of the two problems.

Both problems are related to the quadratic barycentric transport cost
\[
 \weakcost(\nu\mid\mu)
 =\inf_{X\sim\mu,\,Y\sim\nu}
   \E\bigl[\|X-\E[Y\mid X]\|^2\bigr].
\]
Their optimal values are equal to this cost:
\begin{equation}\label{eq:costs}
 W_2^2(\widetilde\nu,\nu)=\weakcost(\nu\mid\mu)
 =W_2^2(\mu,\bar\mu).
\end{equation}
See \cite[Proposition~1.1]{GJ}, \cite[Corollary~4.4]{ACJ} and
\cite[Theorem~8.3]{KR}; these results are also recalled in Section~2 of
\cite{GLS}. The barycentric transport cost was introduced in \cite{GRST}
in connection with dimension-free concentration of measure for convex functions and transport-entropy inequalities. See
also \cite{GRSST,BBP20} for its study on the line. It belongs to the framework
of weak optimal transport: we refer to \cite{GRST,ABC,BBP} for general
existence and duality results, to the recent work \cite{BPRS} for dual
attainment and its consequences and to
\cite{BP} for a survey of applications.

\subsubsection*{Main result.}
As shown in \cite[Theorem~1.2]{GJ}, optimal transport from $\mu$ to its
backward projection $\bar\mu$ enjoys additional regularity: there always
exists a $1$-Lipschitz transport map $T$, given by the gradient of a
continuously differentiable convex function, such that $T_\#\mu=\bar\mu$.
In particular, the equality
$\bar\mu=\nu$ implies that the Brenier map from $\mu$ to $\nu$ is
$1$-Lipschitz. In fact, \cite[Theorem~2.1]{GJ} shows that these two
properties are equivalent.
Moreover, when $\nu$ is absolutely continuous, \eqref{eq:costs} shows
that the three properties
\[
 \widetilde\nu=\mu,\qquad
 \weakcost(\nu\mid\mu)=W_2^2(\mu,\nu),\qquad
 \bar\mu=\nu
\]
are equivalent. Indeed, $\mu$ is a competitor in \eqref{eq:projections1}
and $\nu$ is a competitor in \eqref{eq:projections2}, both with cost
$W_2^2(\mu,\nu)$, and both projections are unique. Our main result
establishes these properties when $\mu$ has a log-convex density and
$\nu$ a log-concave density with respect to $\gamma_d$.
\begin{theorem}\label{thm:main}
Let $\mu,\nu \in \Ptwo$ be such that $\mu=e^V\gamma_d$ and
$\nu=e^{-W}\gamma_d$, with $V:\R^d\to\R$ convex and
$W:\R^d\to\R\cup\{+\infty\}$ proper, lower semicontinuous and convex.
Then $\widetilde\nu=\mu$, or equivalently $\bar\mu=\nu$. Moreover, the
Brenier map from $\mu$ to $\nu$ is $1$-Lipschitz.
\end{theorem}

As explained above, the last assertion follows from the identity
$\bar\mu=\nu$ by \cite[Theorem~2.1]{GJ}, but it will also follow directly from the proof given below.

\subsubsection*{Idea of the proof.}
The proof combines known facts on the dual problem with one new
argument.

We first recall the known facts. Let $\bar g$ be a convex optimizer for the
dual problem \eqref{eq:dual-forward} below corresponding to the barycentric transport problem between $\mu$ and $\nu$. As observed in \cite{GJ, GLS}, $\bar{g}$ is continuously differentiable with a $1$-Lipschitz gradient, and so the map
$T=\mathrm{Id}-\nabla\bar g$ is also the gradient of a convex function
and is $1$-Lipschitz. Moreover, this single map $T$ transports $\mu$ to $\bar\mu$ and
$\widetilde\nu$ to $\nu$:
$T_\#\mu=\bar\mu$ and $T_\#\widetilde\nu=\nu$.
As shown in \cite{GLS}, the optimality of $\bar{g}$ implies $\int\bar g\dd\mu=\int\bar g\dd\widetilde\nu$.
Since $\mu\leq_c \widetilde\nu$, this equality implies strong constraints on the martingale couplings between $\mu$ and $\widetilde\nu$. More precisely, as observed in \cite{GLS}, a martingale coupling $(N_0,N_1)$ of $\mu$ and
$\widetilde\nu$ is necessarily confined to contact sets on which $\bar g$
is affine and $\nabla\bar g$ is constant. On these sets, the displacement of mass under $T$ is therefore constant, and $T$ acts as a translation.

The new ingredient of the present paper, discovered by AI, concerns the density ratio
$r=d\mu/d\widetilde\nu$, whose existence is justified in the proof.
Under the assumptions of Theorem~\ref{thm:main},
the properties of $T$ and $(N_0,N_1)$ just recalled allow us to show that
$(r(N_0),r(N_1))$ is a submartingale:
\[
 r(N_0)\le\E[r(N_1)\mid N_0].
\]
Integrating gives $\int r^2\dd\widetilde\nu\le1$, hence
$\int(r-1)^2\dd\widetilde\nu=0$ and $\widetilde\nu=\mu$.
The identity $T_\#\widetilde\nu=\nu$ then identifies $T$ as the desired
$1$-Lipschitz Brenier map.

\FloatBarrier
\begin{figure}[!ht]
\centering
\begin{tikzpicture}[x=1cm,y=1cm,>=Stealth,font=\small,
  measure/.style={circle,fill=black,inner sep=1.8pt},
  transport/.style={->,line width=1pt,shorten <=4pt,shorten >=5pt},
  projection/.style={->,densely dashed,line width=.85pt,
                     shorten <=4pt,shorten >=5pt}]
  \fill[blue!7] (1.8,0) ellipse [x radius=2,y radius=1.75];
  \draw[blue!55!black,line width=.7pt]
    (1.8,0) ellipse [x radius=2,y radius=1.75];
  \shade[left color=teal!12,right color=white]
    (9.51125,-1.65)
    -- plot[domain=-1.65:1.65,samples=40,variable=\t]
       ({8.15+.5*\t*\t},\t)
    -- (12.1,1.65) -- (12.1,-1.65) -- cycle;
  \draw[teal!65!black,line width=.7pt]
    plot[domain=-1.65:1.65,samples=40,variable=\t]
      ({8.15+.5*\t*\t},\t);
  \draw[teal!65!black,densely dashed,line width=.7pt]
    (9.51125,1.65) -- (9.82,1.83)
    (9.51125,-1.65) -- (9.82,-1.83);

  \node at (1.65,.18) {$\mathcal K_-(\nu)$};
  \node[font=\footnotesize] at (1.65,-.28) {$\eta\le_c\nu$};
  \node at (10.35,.18) {$\mathcal K_+(\mu)$};
  \node[font=\footnotesize] at (10.35,-.28) {$\mu\le_c\eta$};

  \node[measure,label=left:$\nu$] (nu) at (3.4413,1) {};
  \node[measure,label=left:$\bar\mu$] (barmu) at (3.4413,-1) {};
  \node[measure,label=right:$\widetilde\nu$] (nutilde) at (8.65,1) {};
  \node[measure,label=right:$\mu$] (mu) at (8.65,-1) {};

  \draw[transport] (nutilde) -- node[below=4pt] {$T_\#$} (nu);
  \draw[transport] (mu) -- node[above=4pt] {$T_\#$} (barmu);
  \node[font=\footnotesize] at (6.04565,0)
    {$T=\mathrm{Id}-\nabla\bar g$};

  \draw[projection,teal!70!black]
    (nu) .. controls (4.65,2.2) and (7.45,2.2) ..
    node[pos=.5,above=5pt,font=\footnotesize]
      {forward $W_2$-projection} (nutilde);
  \draw[projection,blue!65!black]
    (mu) .. controls (7.45,-2.2) and (4.65,-2.2) ..
    node[pos=.5,below=5pt,font=\footnotesize]
      {backward $W_2$-projection} (barmu);
\end{tikzpicture}
\caption{A general schematic representation of the two convex-order
projections. The shaded regions are
$\mathcal K_-(\nu)=\{\eta\in\Ptwo:\eta\le_c\nu\}$ and
$\mathcal K_+(\mu)=\{\eta\in\Ptwo:\mu\le_c\eta\}$, both convex under mixtures.}
\label{fig:projections}
\end{figure}
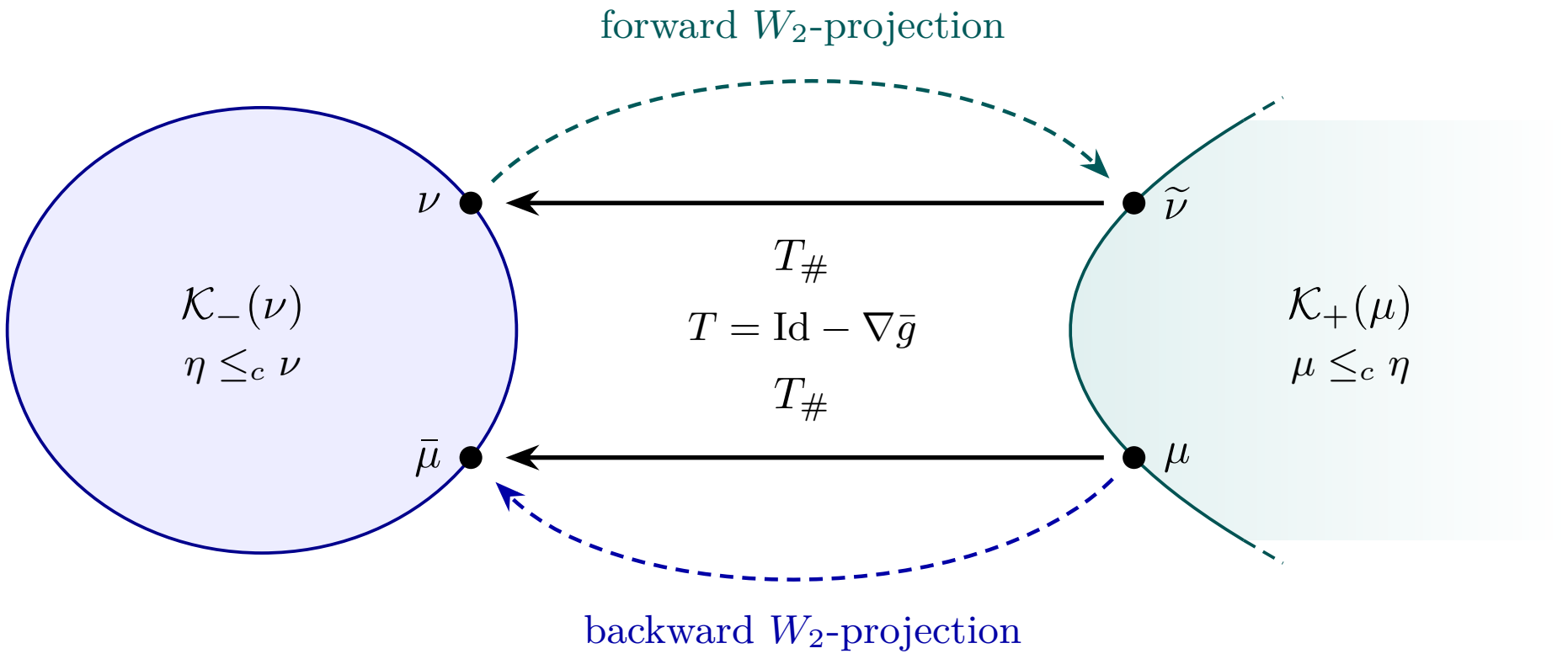
\FloatBarrier

\subsubsection*{Related literature.}
For an account of the classical proofs of Caffarelli's theorem and
related estimates, see \cite{Kolesnikov}. Extensions of the global
regularity theory for Brenier maps include the dimension-free
H\"older estimates of Kolesnikov \cite{KolesnikovHolder} and the
perturbative Lipschitz estimates of Colombo, Figalli and Jhaveri
\cite{CFJ}. Carlier, Figalli and Santambrogio \cite{CFS} obtained
growth and Lipschitz estimates for classes of densities with
polynomial decay. More recently, Ammari and Figalli \cite{AF}
established dimension-free Lipschitz estimates for a family
interpolating between such densities and log-concave densities.

Matrix bounds for the Hessian of the optimal transport potential
were established by Valdimarsson \cite{Valdimarsson}. Related
developments include trace bounds obtained by De Philippis and
Shenfeld \cite{DPS} under log-subharmonicity assumptions, and estimates
for a broader class of convex functions of the Hessian due to Bidoia
\cite{Bidoia}. An entropic approach to global regularity estimates,
including matrix and trace bounds, is developed in \cite{GS}.

Another line of work constructs Lipschitz transport maps without
requiring optimality for the $W_2$ cost. Such transport maps are equally
useful for transferring functional inequalities. Kim and Milman \cite{KimMilman}
introduced a novel construction of Lipschitz transport maps via reverse heat flow. This method was subsequently developed
by Neeman \cite{Neeman}, Mikulincer and
Shenfeld \cite{MS},  and Fathi, Mikulincer and
Shenfeld \cite{FMS}.

\bigskip

The paper is organized as follows. Section~\ref{sec:forward} recalls the
dual formulation of the quadratic barycentric transport problem and the
constraints on martingale couplings induced by dual optimizers.
Section~\ref{sec:proof} is devoted to the proof of
Theorem~\ref{thm:main}.

\section{Dual potential and constraints on martingale couplings}\label{sec:forward}

Throughout this section, $\mu,\nu\in\Ptwo$ and $\mu$ has full support. We recall below several results obtained in \cite{GJ, KR, GLS} about duality and dual attainment for the forward projection problem between $\nu$ and $\mu$ and their consequences in terms of martingale couplings between $\mu$ and $\widetilde\nu$. For the sake of completeness we include short proofs of some of the stated results.

\subsubsection*{The dual problem.}
For a finite convex function $g$, define
\[
 P_2g(y)=\sup_{x\in\R^d}
 \left\{g(x)-\frac12\|x-y\|^2\right\}.
\]
The quadratic barycentric transport cost has the following dual formulation:
\begin{equation}\label{eq:dual-forward}
 \frac12W_2^2(\widetilde\nu,\nu)
 =\frac12\weakcost(\nu\mid\mu)
 =\sup_g\left\{\int g\dd\mu-\int P_2g\dd\nu\right\},
\end{equation}
where the supremum runs over finite convex functions $g$ such that
$P_2g\in L^1(\nu)$. Moreover, the supremum is always attained (see
\cite[Theorem~1.2(a)]{GJ} and \cite[Lemma~1]{GLS}).
This duality formula is a particular case of the general Kantorovich dual formulation of weak transport problems \cite{GRST,ABC,BBP,BPRS}.
Note that for any admissible function $g$, the integral of $g$ with respect to $\mu$ is finite. Namely, $g$ has an affine minorant, and choosing
$y_0$ with $P_2g(y_0)<\infty$ gives
$g(x)\le P_2g(y_0)+\|x-y_0\|^2/2$.

\subsubsection*{Regularity of the optimizer.}
Fix an optimizer $\bar g$ in \eqref{eq:dual-forward}. We check
that it is continuously differentiable with a $1$-Lipschitz gradient.
The identity
\[
 P_2\bar g(y)=\sup_{u\in\R^d}
 \left\{\bar g(y+u)-\frac12\|u\|^2\right\}
\]
shows that $P_2\bar g$ is convex and lower semicontinuous; it is proper
because $P_2\bar g\in L^1(\nu)$ and $P_2\bar g\ge\bar g$.
Set $h=Q_2(P_2\bar g)$ with
\[
 Q_2k(x):=\inf_y\left\{k(y)+\frac12\|x-y\|^2\right\}.
\]
The Moreau envelope $h$ is finite, convex, continuously differentiable with a $1$-Lipschitz
gradient (see e.g. \cite[Theorems 6.55 and 6.60]{Beck}).
We claim that
\[
 \bar g\le h,\qquad P_2h=P_2\bar g.
\]
Indeed, the first inequality follows from
$\bar g(x)\le P_2\bar g(y)+\|x-y\|^2/2$. For the second equality, note that $P_2Q_2k\le k$ always holds. Applied to $k=P_2\bar{g}$, this yields $P_2h \leq P_2 \bar{g} \leq P_2 h$, using the first inequality and the monotonicity of $P_2$, and so $P_2h=P_2\bar g$.  
Thus $h$ is admissible in \eqref{eq:dual-forward}, and optimality of $\bar{g}$ implies
\[
 \int(h-\bar g)\dd\mu=0.
\]
Since $h-\bar g$ is continuous and nonnegative and $\mu$ has full
support, $h=\bar g$ everywhere. In particular, we can set
\begin{equation}\label{eq:potentials}
 \phi(x)=\frac12\|x\|^2-\bar g(x),
 \qquad T=\nabla\phi=\mathrm{Id}-\nabla\bar g.
\end{equation}
Since $\bar{g}$ is convex, continuously differentiable with a $1$-Lipschitz gradient, it follows that the function $\phi$ is also convex and its gradient $T$ is $1$-Lipschitz.

The following lemma (which is \cite[Lemma~3]{GLS}) shows that $\bar{g}$ saturates the convex order relation between $\mu$ and $\widetilde{\nu}$.
\begin{lemma}
\label{lem:slack}
The optimizer $\bar g$ and the map $T$ satisfy
\begin{equation}\label{eq:slack}
 \int\bar g\dd\mu=\int\bar g\dd\widetilde\nu,
 \qquad T_\#\widetilde\nu=\nu.
\end{equation}
\end{lemma}

\begin{proof}
Let $(A,B)$ be an optimal coupling of $\widetilde\nu$ and $\nu$.
By convex order, the definition of $P_2$ and \eqref{eq:dual-forward},
\[
 \begin{aligned}
 \frac12W_2^2(\widetilde\nu,\nu)
 &=\int\bar g\dd\mu-\int P_2\bar g\dd\nu\\
 &\le\int\bar g\dd\widetilde\nu-\int P_2\bar g\dd\nu\\
 &\le\frac12\E\|A-B\|^2
 =\frac12W_2^2(\widetilde\nu,\nu).
 \end{aligned}
\]
Equality throughout gives the first identity and, almost surely,
\[
 \bar g(A)-P_2\bar g(B)=\frac12\|A-B\|^2.
\]
Thus $A$ attains the supremum defining $P_2\bar g(B)$. Since $\bar g$
is differentiable, the first-order condition gives
$\nabla\bar g(A)=A-B$, hence $B=T(A)$. Thus $T_\#\widetilde\nu=\nu$.
\end{proof}

\subsubsection*{A martingale on affine parts of $\bar g$.}
Since $\mu\le_c\widetilde\nu$, Strassen's theorem \cite{Strassen} gives a
martingale coupling $(N_0,N_1)$ of $\mu$ and $\widetilde\nu$.
By conditional Jensen and \eqref{eq:slack}, it easily follows that
\begin{equation}\label{eq:jensen-equality}
 \E[\bar g(N_1)\mid N_0]=\bar g(N_0)
\end{equation}
almost surely.
Set
\begin{equation}\label{eq:vars}
 U=\nabla\bar g(N_0)=N_0-T(N_0).
\end{equation}
By convexity of $\bar{g}$, the quantity
\[
 \bar g(N_1)-\bar g(N_0)-U\cdot(N_1-N_0)
\]
is nonnegative. Its conditional expectation given $N_0$ is zero by
\eqref{eq:jensen-equality} and the martingale property. 
Hence the gap vanishes almost
surely:
\[
 \bar g(N_1)=\bar g(N_0)+U\cdot(N_1-N_0)\qquad \text{a.s.}
\]

More geometrically, for $\mu$-almost every $x$, the conditional law of
$N_1$ given $N_0=x$ is supported on the closed convex contact set
\[
 C_{\bar g}(x)=
 \bigl\{z:\bar g(z)=\bar g(x)+\nabla\bar g(x)\cdot(z-x)\bigr\}.
\]
On this set, $\bar g$ is affine and its gradient is constant:
the supporting plane at $x$ is also a supporting plane at every point
of $C_{\bar g}(x)$. Consequently, $T$ acts as a translation on this
contact set:
\[
 T(z)=z-\nabla\bar g(x),\qquad  \forall z\in C_{\bar g}(x).
\]
The martingale moves within this set, so in particular
\begin{equation}\label{eq:displacement}
 \nabla\bar g(N_1)=U,\qquad T(N_i)=N_i-U\quad(i=0,1).
\end{equation}
This constant-displacement property was already observed in
\cite[Proposition~14]{GLS}; we refer to \cite{GLS} for more details on
the stable convex pavings associated with the barycentric transport
problem. For the broader theory of convex pavings for multidimensional
martingale transport, see \cite{DMT,OS}.
The proof of Theorem \ref{thm:main} given below will use \eqref{eq:jensen-equality} to compare Hessians
and \eqref{eq:displacement} to compare densities.

\subsubsection*{A common transport map.}
The same map $T$ satisfies
\begin{equation}\label{eq:shared-map}
 T_\#\mu=\bar\mu,\qquad T_\#\widetilde\nu=\nu.
\end{equation}
The second identity in \eqref{eq:shared-map}
is Lemma~\ref{lem:slack}. The first identity is the backward projection property of
\cite[Theorem~1.2]{GJ}; it also follows directly from the martingale
construction above, as in \cite[Proposition~13]{GLS}.
Indeed, \eqref{eq:displacement} gives
$\E[T(N_1)\mid N_0]=T(N_0)$, and since $T(N_1)\sim\nu$, we obtain
$T_\#\mu\le_c\nu$ by conditional Jensen. The proof of
Lemma~\ref{lem:slack} also shows that $(N_1,T(N_1))$ is an optimal
coupling of $\widetilde\nu$ and $\nu$. Hence, by
\eqref{eq:displacement} and \eqref{eq:costs},
\[
 W_2^2(\mu,T_\#\mu)
 \le\E\|U\|^2
 =W_2^2(\widetilde\nu,\nu)
 =W_2^2(\mu,\bar\mu).
\]
Thus $T_\#\mu$ is a minimizer of the backward problem, and its uniqueness
gives $T_\#\mu=\bar\mu$. 
In view of these two pushforward identities, it remains to prove that
$\widetilde\nu=\mu$ under the assumptions of Theorem~\ref{thm:main}.

\section{Proof of \texorpdfstring{Theorem~\ref{thm:main}}{Theorem 1.1}}\label{sec:proof}

We first turn \eqref{eq:jensen-equality} into a
comparison of Hessians. This will then allow us to compare density ratios
along the martingale from Section~\ref{sec:forward}.
Inequalities between symmetric matrices refer to the positive
semidefinite order.

\begin{lemma}\label{lem:matrix}
Let $g:\R^d\to\R$ be convex, continuously differentiable with a $1$-Lipschitz gradient. Let
$(X_0,X_1)$ be a martingale with absolutely continuous marginals in
$\Ptwo$, and assume that $\E[g(X_1)\mid X_0]=g(X_0)$. Then
\begin{equation}\label{eq:matrix}
 D^2g(X_0)\le\E[D^2g(X_1)\mid X_0]
\end{equation}
almost surely, where $D^2g$ is defined Lebesgue almost everywhere.
\end{lemma}

\begin{proof}
Fix $v\in\R^d$ and $t\ne0$ and consider the finite difference operator
\[
\Delta_{t,v}k(x)=\frac{k(x+tv)+k(x-tv)-2k(x)}{t^2},
\]
defined for every function $k$ on $\R^d$. Since $\E[X_1\pm tv\mid X_0]=X_0\pm tv$,
conditional Jensen gives
$g(X_0\pm tv)\le\E[g(X_1\pm tv)\mid X_0]$. 
Adding these two inequalities and subtracting twice the identity $g(X_0)=\E[g(X_1)\mid X_0]$
yields
\[
 \Delta_{t,v}g(X_0)\le\E[\Delta_{t,v}g(X_1)\mid X_0].
\]
By convexity and the Lipschitz bound on $\nabla g$, we easily see that
$0\le\Delta_{t,v}g\le\|v\|^2$. By Rademacher's theorem, $\nabla g$ is differentiable
Lebesgue almost everywhere, and at each such point $x$ we have
$\Delta_{t,v}g(x)\to v^{\mathsf T}D^2g(x)v$, as $t\to 0$. Since $X_0$ and $X_1$ have
absolutely continuous laws, this convergence holds at both random points
almost surely. Conditional dominated convergence therefore
yields
\[
 v^{\mathsf T}D^2g(X_0)v\le\E[v^{\mathsf T}D^2g(X_1)v\mid X_0]
 \quad\text{almost surely}.
\]
This holds simultaneously for all $v$ in a countable dense set, hence for
all $v$ by continuity. This gives \eqref{eq:matrix}. 
\end{proof}

\begin{proof}[Proof of Theorem~\ref{thm:main}]
We first assume that $V$ and $W$ are finite convex functions
(Steps~1--3). Step~4 then allows
$W$ to take the value $+\infty$. In Steps~1--3, we write $m$ and $n$ for
the Lebesgue densities of $\mu$ and $\nu$; both are strictly positive
everywhere. We use the notation and results of Section~\ref{sec:forward}. In particular, we fix a martingale $(N_0,N_1)$ with marginals $\mu$ and $\widetilde\nu$ and we denote by $\bar{g}$ a convex dual optimizer of \eqref{eq:dual-forward} which is automatically continuously differentiable with a $1$-Lipschitz gradient. The $1$-Lipschitz map $T=\mathrm{Id}-\nabla\bar{g}$ is the Brenier map transporting $\widetilde\nu$ to $\nu$. The displacement of mass is almost surely constant along the martingale: $T(N_0)=N_0-U$ and $T(N_1) = N_1-U$ with $U = \nabla \bar{g}(N_0)$.

\medskip\noindent
\emph{Step 1: The density formula for the forward projection.}
First, let us show that $\widetilde\nu$ is absolutely continuous. Indeed, let $A$ be a
Borel set of Lebesgue measure $0$. Since $T$ is Lipschitz, $T(A)$ is also of Lebesgue measure $0$,
and since $T_\#\widetilde\nu=\nu$,
\[
 \widetilde\nu(A)\le\nu(T(A))=0.
\]
We write $\widetilde n$ for the density of $\widetilde\nu$.
Since $\widetilde\nu$ and $\nu$ are absolutely continuous and
$T=\nabla\phi$ for the convex function $\phi(x) = \|x\|^2/2 - \bar{g}(x)$, $x\in \R^d$, the change of variables formula
for gradients of convex functions
\cite[Theorem~4.8(iii)]{Villani}
gives, Lebesgue almost everywhere,
\begin{equation}\label{eq:density}
 \widetilde n(x)=n(Tx)\det DT(x)=n(Tx)\det B(x).
\end{equation}
Here $B(x)=DT(x)=D^2\phi(x)=I-D^2\bar g(x)$ is defined Lebesgue almost
everywhere, since $T$ is Lipschitz (and it coincides almost everywhere with
the Alexandrov Hessian of $\phi$ used in \cite{Villani}). Since $\phi$ and
$\bar g$ are convex, $0\le B\le I$.
Since $N_0$ and $N_1$ have absolutely continuous laws,
\eqref{eq:density} holds at $x=N_0$ and at $x=N_1$ almost surely.

Applying Lemma~\ref{lem:matrix} with
$g=\bar g$ and $(X_0,X_1)=(N_0,N_1)$ immediately yields 
\begin{equation}\label{eq:matrix-use}
 B(N_0)\ge\E[B(N_1)\mid N_0].
\end{equation}

\medskip\noindent
\emph{Step 2: A submartingale inequality for the density ratio.}
Define $r=m/\widetilde n$, with $r=+\infty$ on $\{\widetilde n=0\}$.
Since $N_1\sim\widetilde\nu$, we have
\[
 \E[r(N_1)]=\int_{\{\widetilde n>0\}}m(x)\dd x\le1.
\]
For $u,x\in\R^d$ and $A\in\PSD$, define
\begin{equation}\label{eq:F}
 F_u(x,A)
 :=\frac{m(x)}{n(x-u)\det A}
 =\frac{\exp\!\left(V(x)+W(x-u)-u\cdot x+\frac12\|u\|^2\right)}
 {\det A}.
\end{equation}
Here $\PSD$ denotes the cone of positive semidefinite symmetric matrices,
and we use the convention $1/0=+\infty$.
For fixed $u$, this function is jointly log-convex, hence convex, in $(x,A)$,
by convexity of $V$, $W$ and $-\log\det$ (with $-\log0=+\infty$).
Moreover, $F_u(x,A)$ is
nonincreasing in $A$ for the positive semidefinite order.

As recalled above, $T(N_0)=N_0-U$ and $T(N_1)= N_1 - U$ with the same displacement $U = \nabla \bar{g}(N_0)$ along the martingale. 
Hence, by \eqref{eq:density},
\begin{equation}\label{eq:r-F}
 r(N_0)=F_U(N_0,B(N_0))\qquad\text{and}\qquad  r(N_1)=F_U(N_1,B(N_1)).
\end{equation}
By the conditional Jensen inequality, the martingale property $\E[N_1\mid N_0]=N_0$ a.s., and the matrix inequality \eqref{eq:matrix-use}, we get, almost surely,
\begin{equation}\label{eq:submartingale}
\begin{aligned}
\E[r(N_1)\mid N_0]
 &= \E[F_U(N_1,B(N_1))\mid N_0]\\
 &\geq F_U(N_0,\E[B(N_1)\mid N_0])\\
 &\geq F_U(N_0,B(N_0))=r(N_0).
\end{aligned}
\end{equation}

Since $r(N_1)$ is integrable, this implies $r(N_0)<\infty$ almost surely,
hence $\mu(\{\widetilde n=0\})=0$ and $\mu\ll\widetilde\nu$.
Thus $r=d\mu/d\widetilde\nu$ and $\int r\dd\widetilde\nu=1$.

\medskip\noindent
\emph{Step 3: Variance rigidity.}
Since $N_0\sim\mu$,
$N_1\sim\widetilde\nu$ and $\int r\dd\widetilde\nu=1$, taking expectations in \eqref{eq:submartingale} yields
\[
 \int r^2\dd\widetilde\nu
 =\int r\dd\mu
 =\E[r(N_0)]\le\E[r(N_1)]=1.
\]
Thus $r\in L^2(\widetilde\nu)$ and
\begin{equation}\label{eq:variance}
 0\le\int(r-1)^2\dd\widetilde\nu
 =\int r^2\dd\widetilde\nu-1\le0.
\end{equation}
Hence $r=1$ $\widetilde\nu$-almost everywhere, that is,
$\widetilde\nu=\mu$.

According to \eqref{eq:shared-map}, this implies that
\[
 \bar\mu=T_\#\mu=T_\#\widetilde\nu=\nu.
\]
Since $T=\nabla\phi$ with $\phi$ convex, it is the Brenier map from
$\mu$ to $\nu$ \cite{Brenier} and it is $1$-Lipschitz by construction.
This proves the theorem when $V$ and $W$ are finite.

\medskip\noindent
\emph{Step 4: Removing the finiteness assumption on the target potential.}
We now allow $W$ to take the value $+\infty$, and keep $\mu$ fixed. We
approximate $W$ from below using its representation as a supremum of
affine minorants (see \cite[Theorem~12.1]{Rockafellar}).
Let $(\ell_j)_{j\ge1}$ be a countable family
of affine functions whose supremum is $W$, and set
$W_k=\max(\ell_1,\dots,\ell_k)$. The functions $W_k$ are finite, convex
and Lipschitz, and $W_k\uparrow W$. Set
\[
 Z_k=\int e^{-W_k}\dd\gamma_d,
 \qquad \nu_k=Z_k^{-1}e^{-W_k}\gamma_d.
\]
The functions $e^{-W_k}$ decrease to $e^{-W}$ and are bounded by
$e^{-W_1}$, and $e^{-W_1}\gamma_d$ has moments of every order. By
dominated convergence, $Z_k\to1$ and $\nu_k\to\nu$ in $W_2$. Moreover,
$\nu_k=e^{-(W_k+\log Z_k)}\gamma_d$, where $W_k+\log Z_k$ is a finite
convex function. By Steps~1--3, applied to $\mu$ and $\nu_k$, the
forward projection of $\nu_k$ onto $\{\eta:\mu\le_c\eta\}$ is $\mu$. By
\eqref{eq:costs},
\[
 \weakcost(\nu_k\mid\mu)=W_2^2(\mu,\nu_k).
\]
To pass to the limit, we use the stability bound
\begin{equation}\label{eq:stability}
 \left|\sqrt{\weakcost(\rho\mid\mu)}
       -\sqrt{\weakcost(\rho'\mid\mu)}\right|
 \le W_2(\rho,\rho'),\qquad \rho,\rho'\in\Ptwo.
\end{equation}
Indeed, let $(X,Y)$ be optimal for $\weakcost(\rho\mid\mu)$, and use
gluing to construct $Y'$ so that $(Y,Y')$ is optimal for $W_2(\rho,\rho')$.
Writing $\|Z\|_{L^2}=(\E\|Z\|^2)^{1/2}$, Minkowski's inequality and
the $L^2$ contraction of conditional expectation give
\[
 \begin{aligned}
 \sqrt{\weakcost(\rho'\mid\mu)}
 &\le\|X-\E[Y'\mid X]\|_{L^2}\\
 &\le\|X-\E[Y\mid X]\|_{L^2}+\|Y-Y'\|_{L^2}\\
 &=\sqrt{\weakcost(\rho\mid\mu)}+W_2(\rho,\rho').
 \end{aligned}
\]
Exchanging $\rho$ and $\rho'$ proves \eqref{eq:stability}.
We can now let $k\to\infty$: by \eqref{eq:stability} and the continuity
of $W_2$, we obtain
\[
 \weakcost(\nu\mid\mu)=W_2^2(\mu,\nu).
\]
By \eqref{eq:costs}, this means that $\mu$ attains the forward minimum.
Since $\nu$ is absolutely continuous, the forward projection is unique,
so $\widetilde\nu=\mu$. We conclude as in Step~3.
\end{proof}

\subsubsection*{Acknowledgements.}
The author thanks Fanch Coudreuse, Hugo Malamut and Maxime Sylvestre
for very helpful discussions concerning this note. We are currently
discussing possible extensions of the proof method developed here to
other settings.

The author is supported by the Agence nationale de la recherche (ANR),
Grant ANR-23-CE40-0017 (Project SOCOT).

\subsubsection*{Use of artificial intelligence.}
The author used ChatGPT (OpenAI) to explore proof strategies and to
assist with exposition, editing and bibliographic research. In
particular, ChatGPT suggested the submartingale argument for the
density ratio and the resulting variance argument, which form the
main new ingredient of the proof. The author takes sole responsibility
for the content of this paper.


\begin{thebibliography}{GRSST18}
\raggedright
\bibitem[ABC19]{ABC}
J.-J.~Alibert, G.~Bouchitt\'e and T.~Champion,
\emph{A new class of costs for optimal transport planning},
European J. Appl. Math. \textbf{30} (2019), no.~6, 1229--1263.
\href{https://doi.org/10.1017/S0956792518000669}
{doi:10.1017/S0956792518000669}.

\bibitem[ACJ20]{ACJ}
A.~Alfonsi, J.~Corbetta and B.~Jourdain,
\emph{Sampling of probability measures in the convex order by Wasserstein
projection}, Ann. Inst. Henri Poincar\'e Probab. Stat.
\textbf{56} (2020), no.~3, 1706--1729.
\href{https://doi.org/10.1214/19-AIHP1014}{doi:10.1214/19-AIHP1014}.

\bibitem[AJ26]{AJ}
A.~Alfonsi and B.~Jourdain,
\emph{Wasserstein projections in the convex order:
regularity and characterization in the quadratic Gaussian case},
Electron. J. Probab. \textbf{31} (2026),
Paper No.~64, 1--29.
\href{https://doi.org/10.1214/26-EJP1515}
{doi:10.1214/26-EJP1515}.

\bibitem[AF26]{AF}
B.~Ammari and A.~Figalli,
\emph{A dimension-free interpolation of Caffarelli's contraction theorem},
preprint (2026),
\href{https://arxiv.org/abs/2605.24443}{arXiv:2605.24443}.

\bibitem[BBP19]{BBP}
J.~Backhoff-Veraguas, M.~Beiglb\"ock and G.~Pammer,
\emph{Existence, duality, and cyclical monotonicity for weak transport
costs}, Calc. Var. Partial Differential Equations \textbf{58} (2019),
no.~6, Paper No.~203, 28~pp.
\href{https://doi.org/10.1007/s00526-019-1624-y}{doi:10.1007/s00526-019-1624-y}.

\bibitem[BBP20]{BBP20}
J.~Backhoff-Veraguas, M.~Beiglb\"ock and G.~Pammer,
\emph{Weak monotone rearrangement on the line},
Electron. Commun. Probab. \textbf{25} (2020), Paper No.~18, 1--16.
\href{https://doi.org/10.1214/20-ECP292}{doi:10.1214/20-ECP292}.

\bibitem[BP22]{BP}
J.~Backhoff-Veraguas and G.~Pammer,
\emph{Applications of weak transport theory}, Bernoulli \textbf{28}
(2022), no.~1, 370--394.
\href{https://doi.org/10.3150/21-BEJ1346}{doi:10.3150/21-BEJ1346}.

\bibitem[Bec17]{Beck}
A.~Beck,
\emph{First-Order Methods in Optimization},
MOS-SIAM Series on Optimization, vol.~25,
Society for Industrial and Applied Mathematics, Philadelphia, PA, 2017.
\href{https://doi.org/10.1137/1.9781611974997}
{doi:10.1137/1.9781611974997}.

\bibitem[BPRS25]{BPRS}
M.~Beiglb\"ock, G.~Pammer, L.~Riess and S.~Schrott,
\emph{The fundamental theorem of weak optimal transport},
preprint (2025),
\href{https://arxiv.org/abs/2501.16316}{arXiv:2501.16316}.

\bibitem[Bid26]{Bidoia}
A.~Bidoia,
\emph{Global estimates on the Brenier map},
preprint (2026),
\href{https://arxiv.org/abs/2605.23731}{arXiv:2605.23731}.

\bibitem[Bre91]{Brenier}
Y.~Brenier,
\emph{Polar factorization and monotone rearrangement of vector-valued
functions}, Comm. Pure Appl. Math. \textbf{44} (1991), no.~4, 375--417.
\href{https://doi.org/10.1002/cpa.3160440402}{doi:10.1002/cpa.3160440402}.

\bibitem[Caf00]{Caffarelli}
L.~A.~Caffarelli,
\emph{Monotonicity properties of optimal transportation and the FKG and
related inequalities}, Comm. Math. Phys. \textbf{214} (2000), no.~3,
547--563.
\href{https://doi.org/10.1007/s002200000257}{doi:10.1007/s002200000257}.
Erratum, ibid. \textbf{225} (2002), no.~2, 449--450.
\href{https://doi.org/10.1007/s002200100560}{doi:10.1007/s002200100560}.

\bibitem[CFS26]{CFS}
G.~Carlier, A.~Figalli and F.~Santambrogio,
\emph{On optimal transport maps between $1/d$-concave densities},
Ann. Inst. H. Poincar\'e C Anal. Non Lin\'eaire
\textbf{43} (2026), no.~2, 483--500.
\href{https://doi.org/10.4171/AIHPC/148}{doi:10.4171/AIHPC/148}.

\bibitem[CP23]{CP}
S.~Chewi and A.-A.~Pooladian,
\emph{An entropic generalization of Caffarelli's contraction theorem via
covariance inequalities}, C. R. Math. Acad. Sci. Paris \textbf{361}
(2023), 1471--1482.
\href{https://doi.org/10.5802/crmath.486}{doi:10.5802/crmath.486}.

\bibitem[CFJ17]{CFJ}
M.~Colombo, A.~Figalli and Y.~Jhaveri,
\emph{Lipschitz changes of variables between perturbations
of log-concave measures},
Ann. Sc. Norm. Super. Pisa Cl. Sci. (5) \textbf{17} (2017),
no.~4, 1491--1519.
\href{https://doi.org/10.2422/2036-2145.201510_009}
{doi:10.2422/2036-2145.201510\_009}.

\bibitem[CE02]{CorderoErausquin2002}
D.~Cordero-Erausquin,
\emph{Some applications of mass transport to Gaussian-type inequalities},
Arch. Ration. Mech. Anal. \textbf{161} (2002), no.~3, 257--269.
\href{https://doi.org/10.1007/s002050100185}
{doi:10.1007/s002050100185}.

\bibitem[CFM04]{CFM}
D.~Cordero-Erausquin, M.~Fradelizi and B.~Maurey,
\emph{The (B) conjecture for the Gaussian measure of dilates of
symmetric convex sets and related problems},
J. Funct. Anal. \textbf{214} (2004), no.~2, 410--427.
\href{https://doi.org/10.1016/j.jfa.2003.12.001}
{doi:10.1016/j.jfa.2003.12.001}.

\bibitem[CFP18]{CourtadeFathiPananjady2018}
T.~A.~Courtade, M.~Fathi and A.~Pananjady,
\emph{Quantitative stability of the entropy power inequality},
IEEE Trans. Inform. Theory \textbf{64} (2018), no.~8, 5691--5703.
\href{https://doi.org/10.1109/TIT.2018.2808161}
{doi:10.1109/TIT.2018.2808161}.

\bibitem[DMT19]{DMT}
H.~De March and N.~Touzi,
\emph{Irreducible convex paving for decomposition of multidimensional
martingale transport plans},
Ann. Probab. \textbf{47} (2019), no.~3, 1726--1774.
\href{https://doi.org/10.1214/18-AOP1295}{doi:10.1214/18-AOP1295}.

\bibitem[DF17]{DePhilippisFigalli2017}
G.~De Philippis and A.~Figalli,
\emph{Rigidity and stability of Caffarelli's log-concave
perturbation theorem},
Nonlinear Anal. \textbf{154} (2017), 59--70.
\href{https://doi.org/10.1016/j.na.2016.10.006}
{doi:10.1016/j.na.2016.10.006}.


\bibitem[DPS25]{DPS}
G.~De Philippis and Y.~Shenfeld,
\emph{Optimal transport maps, majorization, and log-subharmonic measures},
Ann. H. Lebesgue \textbf{8} (2025), 925--963.
\href{https://doi.org/10.5802/ahl.251}{doi:10.5802/ahl.251}.

\bibitem[FGP20]{FGP}
M.~Fathi, N.~Gozlan and M.~Prod'homme,
\emph{A proof of the Caffarelli contraction theorem via entropic
regularization}, Calc. Var. Partial Differential Equations
\textbf{59} (2020), no.~3, Paper No.~96.
\href{https://doi.org/10.1007/s00526-020-01754-0}{doi:10.1007/s00526-020-01754-0}.

\bibitem[FMS24]{FMS}
M.~Fathi, D.~Mikulincer and Y.~Shenfeld,
\emph{Transportation onto log-Lipschitz perturbations},
Calc. Var. Partial Differential Equations \textbf{63} (2024),
no.~3, Paper No.~61, 25~pp.
\href{https://doi.org/10.1007/s00526-023-02652-x}
{doi:10.1007/s00526-023-02652-x}.

\bibitem[GJ20]{GJ}
N.~Gozlan and N.~Juillet,
\emph{On a mixture of Brenier and Strassen theorems},
Proc. Lond. Math. Soc. (3) \textbf{120} (2020), no.~3, 434--463.
\href{https://doi.org/10.1112/plms.12302}{doi:10.1112/plms.12302}.

\bibitem[GLS26]{GLS}
N.~Gozlan, T.~Le Gouic and P.-M.~Samson,
\emph{On the quadratic barycentric transport problem},
Calc. Var. Partial Differential Equations, to appear.

\bibitem[GMO26]{GMO}
N.~Gozlan, H.~Malamut and S.-I.~Ohta,
\emph{A Brenier--Strassen theorem on $\mathrm{CAT}(\kappa)$ spaces},
preprint (2026),
\href{https://arxiv.org/abs/2607.26671}{arXiv:2607.26671}.

\bibitem[GRSST18]{GRSST}
N.~Gozlan, C.~Roberto, P.-M.~Samson, Y.~Shu and P.~Tetali,
\emph{Characterization of a class of weak transport-entropy inequalities
on the line}, Ann. Inst. Henri Poincar\'e Probab. Stat. \textbf{54}
(2018), no.~3, 1667--1693.
\href{https://doi.org/10.1214/17-AIHP851}{doi:10.1214/17-AIHP851}.

\bibitem[GRST17]{GRST}
N.~Gozlan, C.~Roberto, P.-M.~Samson and P.~Tetali,
\emph{Kantorovich duality for general transport costs and applications},
J. Funct. Anal. \textbf{273} (2017), no.~11, 3327--3405.
\href{https://doi.org/10.1016/j.jfa.2017.08.015}{doi:10.1016/j.jfa.2017.08.015}.

\bibitem[GS25]{GS}
N.~Gozlan and M.~Sylvestre,
\emph{Global regularity estimates for optimal transport via entropic
regularisation}, preprint (2025),
\href{https://arxiv.org/abs/2501.11382}{arXiv:2501.11382}.

\bibitem[Har04]{Harge2004}
G.~Harg\'e,
\emph{A convex/log-concave correlation inequality for Gaussian measure
and an application to abstract Wiener spaces},
Probab. Theory Related Fields \textbf{130} (2004), no.~3, 415--440.
\href{https://doi.org/10.1007/s00440-004-0365-8}
{doi:10.1007/s00440-004-0365-8}.

\bibitem[KM12]{KimMilman}
Y.-H.~Kim and E.~Milman,
\emph{A generalization of Caffarelli's contraction theorem via
(reverse) heat flow}, Math. Ann. \textbf{354} (2012), no.~3, 827--862.
\href{https://doi.org/10.1007/s00208-011-0749-x}
{doi:10.1007/s00208-011-0749-x}.

\bibitem[KR24]{KR}
Y.-H.~Kim and Y.~Ruan,
\emph{Backward and forward Wasserstein projections in stochastic order},
J. Funct. Anal. \textbf{286} (2024), no.~2, Paper No.~110201.
\href{https://doi.org/10.1016/j.jfa.2023.110201}{doi:10.1016/j.jfa.2023.110201}.

\bibitem[Kol10]{KolesnikovHolder}
A.~V.~Kolesnikov,
\emph{Global H\"older estimates for optimal transportation},
Math. Notes \textbf{88} (2010), no.~5--6, 678--695.
\href{https://doi.org/10.1134/S0001434610110076}
{doi:10.1134/S0001434610110076}.

\bibitem[Kol11]{Kolesnikov}
A.~V.~Kolesnikov,
\emph{Mass transportation and contractions},
preprint (2011),
\href{https://arxiv.org/abs/1103.1479}{arXiv:1103.1479}.

\bibitem[MS23]{MS}
D.~Mikulincer and Y.~Shenfeld,
\emph{On the Lipschitz properties of transportation along heat flows},
in \emph{Geometric Aspects of Functional Analysis},
Lecture Notes in Mathematics, vol.~2327,
Springer, Cham, 2023, pp.~269--290.
\href{https://doi.org/10.1007/978-3-031-26300-2_9}
{doi:10.1007/978-3-031-26300-2\_9}.

\bibitem[Mil18]{Milman2018}
E.~Milman,
\emph{Spectral estimates, contractions and hypercontractivity},
J. Spectr. Theory \textbf{8} (2018), no.~2, 669--714.
\href{https://doi.org/10.4171/JST/210}
{doi:10.4171/JST/210}.

\bibitem[Nee22]{Neeman}
J.~Neeman,
\emph{Lipschitz changes of variables via heat flow},
preprint (2022),
\href{https://arxiv.org/abs/2201.03403}{arXiv:2201.03403}.

\bibitem[OS17]{OS}
J.~Ob{\l}\'oj and P.~Siorpaes,
\emph{Structure of martingale transports in finite dimensions},
preprint (2017),
\href{https://arxiv.org/abs/1702.08433}{arXiv:1702.08433}.

\bibitem[Roc70]{Rockafellar}
R.~T.~Rockafellar,
\emph{Convex Analysis}, Princeton Mathematical Series, vol.~28,
Princeton University Press, Princeton, NJ, 1970; reprinted in the
Princeton Landmarks in Mathematics series, 1997.

\bibitem[Str65]{Strassen}
V.~Strassen,
\emph{The existence of probability measures with given marginals},
Ann. Math. Statist. \textbf{36} (1965), no.~2, 423--439.
\href{https://doi.org/10.1214/aoms/1177700153}{doi:10.1214/aoms/1177700153}.

\bibitem[Val07]{Valdimarsson}
S.~I.~Valdimarsson,
\emph{On the Hessian of the optimal transport potential},
Ann. Sc. Norm. Super. Pisa Cl. Sci. (5) \textbf{6} (2007), no.~3,
441--456.
\href{https://doi.org/10.2422/2036-2145.2007.3.04}
{doi:10.2422/2036-2145.2007.3.04}.

\bibitem[Vil03]{Villani}
C.~Villani,
\emph{Topics in Optimal Transportation},
Graduate Studies in Mathematics, vol.~58,
American Mathematical Society, Providence, RI, 2003.
\href{https://doi.org/10.1090/gsm/058}
{doi:10.1090/gsm/058}.
\end{thebibliography}
\end{document}